\documentclass[11pt,reqno,letterpaper]{amsart}
\usepackage[T1]{fontenc}
\usepackage{lmodern,amssymb,mathtools}
\usepackage[expansion=false]{microtype}
\usepackage[letterpaper,textwidth=6.5in,textheight=9.19in,centering,headheight=14pt,headsep=15pt]{geometry}
\usepackage{xcolor}
\definecolor{linkblue}{RGB}{18,65,100}
\usepackage[unicode,colorlinks=true,allcolors=linkblue,bookmarksnumbered=true]{hyperref}
\hypersetup{
  pdftitle={The strong Atiyah conjecture for torsion-free subgroups of hyperbolic groups},
  pdfauthor={Elena I. Bunina, Alexei Miasnikov, Kyrylo Muliarchyk},
  pdfsubject={Group theory and operator algebras},
  pdfkeywords={Strong Atiyah conjecture, hyperbolic groups, von Neumann dimension, zero divisors}
}
\newtheorem{mainthm}{Theorem}

\newtheorem{maincor}[mainthm]{Corollary}
\newtheorem{consequence}{Corollary}[mainthm]
\newtheorem{theorem}{Theorem}[section]
\newtheorem{lemma}[theorem]{Lemma}
\newtheorem{proposition}[theorem]{Proposition}
\newtheorem{corollary}[theorem]{Corollary}
\theoremstyle{remark}
\newtheorem{remark}[theorem]{Remark}
\newtheorem{example}[theorem]{Example}
\DeclareMathOperator{\rk}{rk}
\DeclareMathOperator{\supp}{supp}

\title[The strong Atiyah conjecture for subgroups of hyperbolic groups]
{The strong Atiyah conjecture for torsion-free\\
subgroups of hyperbolic groups}
\author[E.~I. Bunina]{Elena I. Bunina}
\author[A. Miasnikov]{Alexei Miasnikov}
\author[K. Muliarchyk]{Kyrylo Muliarchyk}

\begin{document}
\begin{abstract}
We prove the strong Atiyah conjecture over $\mathbb C$ for every
torsion-free subgroup $H$ of a word-hyperbolic group $G$. The division
closure of $\mathbb C[H]$ in the ring of affiliated operators is a skew
field, and $K[H]$ has no zero divisors over any field $K$ of
characteristic zero. The main step realizes the von Neumann rank of a
matrix over $\mathbb C[H]$ as the trace of a projection in a finite
matrix algebra over $C_r^*(H)$. Among equivariant operators satisfying
an exponential bound and annihilating the prescribed kernel, a variational
inequality selects one with exactly this kernel. An adjoint estimate and
a count of geodesic cuts give rapid decay of the coefficients of its
range projection. The construction extends to
subgroups with torsion and to exponentially square-summable coefficients.
The resulting ranks have a common denominator depending only on $G$.
\end{abstract}
\maketitle

\section{Introduction}\label{sec:intro}

Atiyah asked whether a regular covering of a closed manifold can have
nonintegral or even irrational $L^2$-Betti numbers
\cite[p.~72, question~(iii)]{Ati76}. The geometric \emph{Atiyah conjecture}
predicted rationality in general \cite[\S1]{PSZ15} and integrality for
torsion-free deck groups \cite[Conjecture~43]{LR05}.

For a group $H$ whose finite subgroups have bounded order, the
\emph{strong Atiyah conjecture over $\mathbb C$} predicts that every
finite matrix $B$ over $\mathbb C[H]$ satisfies
\[
 \dim_{\mathcal N(H)}\ker B\in d_H^{-1}\mathbb Z,\qquad
 d_H=\operatorname{lcm}\{|F|:F\le H,\ |F|<\infty\}.
\]
Here $\mathcal N(H)$ is the group von Neumann algebra, and an
$\ell\times k$ matrix acts by left convolution from $\ell^2(H)^k$
to $\ell^2(H)^\ell$. For torsion-free $H$ we have $d_H=1$, so the
prediction is integrality \cite[Conjecture~44]{LR05}. The geometric
assertion follows since the $L^2$-Betti numbers are kernel dimensions
of cellular Laplacians over $\mathbb Z[H]$.

The unrestricted strong conjecture replaces $d_H^{-1}\mathbb Z$ by the
additive subgroup of $\mathbb Q$ generated by $1/|F|$ for finite $F\le H$.
Grigorchuk, Linnell, Schick and \.Zuk \cite{GLSZ00} gave a counterexample.
They constructed a closed $7$-manifold $M$ for which every finite subgroup
of $\pi_1(M)$ has order a power of two, yet the third $L^2$-Betti number
of its universal cover is $1/3\notin\mathbb Z[1/2]$.

Even rationality fails in general. Austin \cite{Aus13} obtained an
irrational kernel dimension over a rational group algebra, and
Grabowski \cite{Gra14} gave explicit examples. Pichot, Schick and
\.Zuk \cite{PSZ15} realized a transcendental $L^2$-Betti number on
the universal cover of a closed manifold. In all these examples the
groups have finite subgroups of unbounded order.

Kielak \cite[after Conjecture~2.5]{Kie26} highlighted the lack of a
geometric approach in the torsion-free case and singled out hyperbolic
groups, even for matrices with integral coefficients.

\begin{mainthm}\label{thm:A}
Let $G$ be a word-hyperbolic group and let $H\le G$ be torsion-free.
For every $B\in M_{\ell,k}(\mathbb C[H])$ one has
\[
 \dim_{\mathcal N(H)}\ker B\in\{0,1,\ldots,k\}.
\]
In particular, every nonzero element of $\mathbb C[H]$ acts injectively
on $\ell^2(H)$, and $K[H]$ has no zero divisors for any field $K$ of
characteristic zero.
\end{mainthm}

The ambient group $G$ may have torsion, and $H$ need be neither finitely
generated nor quasiconvex. We construct a projection using the geometry
of $G$ and prove integrality of its trace in $H$.

By the Baum--Connes theorem of Mineyev and Yu \cite[Theorem~20]{MY02}
and Atiyah's $L^2$-index theorem \cite[Theorem~(3.8)]{Ati76}, every matrix projection
over the reduced group $C^*$-algebra $C_r^*(H)$ has integral trace.
The kernel projection of $B$ lies a priori in $M_k(\mathcal N(H))$.
Without a spectral gap, continuous functional calculus alone does not
place it in $M_k(C_r^*(H))$. We extend $B$ over the right cosets of
$H$ in $G$ and construct an equivariant operator $T$ with the same
kernel as this extension. Geodesic estimates for the projection onto
$\overline{\operatorname{ran}T}$ yield a finite matrix projection over
$C_r^*(H)$ of trace $\rk_H B:=k-\dim_{\mathcal N(H)}\ker B$.
The construction itself works even when $H$ has torsion.

The injectivity assertion in Theorem~\ref{thm:A} is Linnell's analytic
zero-divisor conjecture \cite[Conjecture~8.1]{Lin98} for these groups.
The matrix assertion gives a further algebraic consequence. Write
$\mathcal U(H)$ for the ring of operators affiliated to $\mathcal N(H)$.
We prove the following consequence in Section~\ref{sec:index}.

\begin{consequence}\label{cor:division}
For every torsion-free subgroup $H$ of a word-hyperbolic group, the
division closure of $\mathbb C[H]$ in $\mathcal U(H)$ is a skew field.
\end{consequence}

Linnell \cite[Theorem~1.5]{Lin93} proved the strong Atiyah conjecture for
a class containing torsion-free extensions of free groups by elementary
amenable groups. Schreve \cite[Theorem~1.2]{Sch14} treated virtually
compact special groups, and Jaikin-Zapirain
\cite[Corollary~1.2(3)]{JZ19} established the complex-coefficient statement
for this class. By Agol's virtual specialness theorem
\cite[Theorem~1.1]{Ago13}, these results cover hyperbolic groups acting
properly and cocompactly on $\mathrm{CAT}(0)$ cube complexes.
Jaikin-Zapirain and L\'opez-\'Alvarez
\cite[Theorem~1.1 and Corollary~1.3]{JZL20} proved the conjecture over
$\mathbb C$ for locally indicable groups and for one-relator groups.
Brodskii announced that torsion-free one-relator groups are locally
indicable \cite[Theorem~3]{Bro80} and gave the proof in
\cite[Corollary~2.3]{Bro84}.

\subsection{Realizing rank by a projection}
Write $\tau_k$ for the unnormalized matrix trace induced by the
canonical trace on $\mathcal N(H)$, so $\tau_k(I)=k$, and $\Pi_N$
for the orthogonal projection onto a closed subspace $N$.
For any bounded equivariant operator $B$ with domain $\ell^2(H)^k$,
\[
 \dim_{\mathcal N(H)}\ker B=\tau_k(\Pi_{\ker B}),\qquad
 \rk_H B=k-\tau_k(\Pi_{\ker B}).
\]
Equivariance means that $B$ intertwines the right translations.

For the free group on two generators, Linnell adapted Connes's Fredholm
module argument to express the von Neumann rank as the ordinary trace
of a finite-rank difference of range projections \cite[\S10]{Lin98}.
Another approach is available when zero is isolated in the spectrum of
$B^*B$ for $B$ over $\mathbb C[H]$. Then continuous functional calculus
gives $\Pi_{\ker B}\in M_k(C_r^*(H))$. Li, Nowak and Pooya
\cite[Proposition~1]{LNP24} use this spectral gap for the $n$th
cohomological Laplacian to prove integrality of the $n$th $L^2$-Betti
number for torsion-free groups of type $F_{n+1}$ with surjective
assembly map. The gap can fail even for $B=1-\lambda(g)$, where
$\lambda(g)$ is left translation by an element of infinite order
(Remark~\ref{rem:no-gap}).

Our construction gives a projection equivalent to $I-\Pi_{\ker B}$
over $\mathcal N(H)$ without any spectral gap assumption.
Fix a word length $|\cdot|$ on $G$ for a finite symmetric generating set
and use its restriction on $H$. Denote the unit vector at $(j,y)$ in
$\ell^2(J'\times H)$ by $\delta_{j,y}$.

\begin{samepage}
\begin{mainthm}\label{thm:B}
Let $H$ be any subgroup of a word-hyperbolic group $G$.
For every $B\in M_{\ell,k}(\mathbb C[H])$ there are a positive integer
$n$, an orthogonal projection $R\in M_n(C_r^*(H))$ and a partial
isometry $W\in M_{n,k}(\mathcal N(H))$ such that
\[
 W^*W=I-\Pi_{\ker B},\qquad WW^*=R.
\]
In particular,
\begin{equation}\label{eq1}
 \tau_n(R)=\rk_H B .
\end{equation}
The same conclusions hold for any bounded equivariant operator
$B\colon\ell^2(H)^k\to\ell^2(J'\times H)$, with $k$ finite and $J'$
arbitrary, provided there is a $t_0>0$ such that
\[
 \sum_{i=1}^k\sum_{y\in H}e^{2t_0|y|}\,
      |(B^*\delta_{j,1})(i,y)|^2<\infty
 \qquad(j\in J').
\]
\end{mainthm}
\end{samepage}

The exponent $t_0$ is common to all rows. Their weighted norms may be
unbounded as $j$ varies. We call a single row satisfying this condition
for some positive exponent \emph{exponentially square-summable}.
Corollary~\ref{cor:C} below treats arbitrary families of such rows.

\subsection{Outline of the proof}
First suppose $H=G$ and set $N=\ker B$. In Section~\ref{sec:variational}
we construct equivariant operators $T$ whose output at each point of
$G$ lies in $\ell^2(G)^k$. The map $Mw=(Tw)(1)$ determines $T$.
We require $M$ to be self-adjoint, annihilate $N$ and satisfy a fixed
exponential bound. The Gram operators $A=T^*T$ form a compact convex
set of positive contractions. For each $n$ we minimize the trace of
the truncated series $\sum_{j=1}^n(I-A)^j/j$ for $-\log A$.
Compactness yields a single Gram operator satisfying the first-variation
inequalities for all $n$. Testing them on one row at a time gives a
controlled solution of $T^*v=u$ whenever $u\in N^\perp$ has the
prescribed decay. Applying this to translates of the rows of $B$ gives
$\ker T=N$. Thus the projection $P$ onto $\overline{\operatorname{ran}T}$
has trace $\rk_G B$.

To estimate a coefficient $P_g$, cut a geodesic spelling $g=uw$ and put
$x=u$, $y=w^{-1}$. Then $xy^{-1}=g$ and $|x|+|y|=|g|$. The geometry
of the Cayley graph supplies finitely many functions separating all
such pairs with $x\ne y$ (Section~\ref{sec:geometry}). In
Section~\ref{sec5} the adjoint estimate converts bounds on commutators
of these functions with $T$ into estimates for blocks of $P$ between
the separated sets. The cuts in the middle third all count the same
coefficient $P_g$. Their number grows linearly with $|g|$, so each
iteration gains half a power in the weighted $\ell^2$-norm of the
coefficients. The spherical Haagerup inequality then gives operator-norm
approximation by finite matrices over $\mathbb C[G]$ (Section~\ref{sec6}).

For $H\le G$, we arrange that $M$ and $T^*T$ preserve the right
coset spaces of $H$. The variational inequality
still holds for all tests, yet $P$ can mix cosets even for
$3\mathbb Z\le\mathbb Z$ (Example~\ref{ex:cyclic}). In
Section~\ref{sec:subgroup} we translate each output coordinate so that
the resulting projection preserves every coset space. We restrict it
to the identity coset and use a partial isometry to obtain an equivalent
projection in a finite matrix algebra over $C_r^*(H)$. This proves
Theorem~\ref{thm:B}. We use the index theorem only in Section~\ref{sec:index}.

\subsection{Denominators and exponential decay}
A word-hyperbolic group $G$ has only finitely many conjugacy classes
of finite subgroups \cite[Corollary~8]{MS02}. Hence $d_G$ is finite
and $d_H$ divides $d_G$ for every $H\le G$.

\begin{consequence}[Uniform denominators]\label{cor:denominators}
For every word-hyperbolic group $G$ there is an integer $N_G\ge1$ such
that for every subgroup $H\le G$ and every operator $B$ as in
Theorem~\ref{thm:B},
\[
 \rk_H B,\ \dim_{\mathcal N(H)}\ker B
 \ \in\ \frac{1}{N_G}\mathbb Z\,\cap\,\mathbb Z[1/d_H].
\]
\end{consequence}

The ambient group bounds the denominators, while $H$ restricts their
prime divisors. The uniform bound also gives the following consequence
(see Section~\ref{sec:index} for the definition and both proofs).

\begin{consequence}\label{cor:artinian}
For every subgroup $H$ of a word-hyperbolic group, the extended
division closure of $\mathbb C[H]$ in $\mathcal U(H)$ is a semisimple
Artinian ring.
\end{consequence}

For matrices over $\mathbb C[H]$ the strong Atiyah conjecture predicts
the sharper bound $d_H^{-1}\mathbb Z$. Compare this with the convolution algebra
\[
 \mathcal E(H)=\bigcup_{t>0}\left\{a\colon H\to\mathbb C:
       \sum_{h\in H} e^{2t|h|}|a(h)|^2<\infty\right\}.
\]
By Proposition~\ref{prop:analytic-ranks}, the ranks of finite matrices
over $\mathcal E(H)$ are exactly the traces of matrix projections over
$C_r^*(H)$, allowing all matrix sizes.

Applying Roy's construction \cite{Roy99} with strict hyperbolization,
Lafont and Ruffoni \cite[Corollary~1.12 and the beginning of \S1.3]{LR24}
obtain a virtually compact special hyperbolic group $G$ with $d_G=3$
and a class in $K_0(C_r^*(G))$ of trace $-1105/9$. By
\cite[Corollary~1.2(3)]{JZ19}, every matrix over $\mathbb C[G]$ has
rank in $\frac13\mathbb Z$. Write the given class as $[p]-[q]$ with
$q$ of size $m$. The projection $p\oplus(I_m-q)$ has trace $m-1105/9$,
whose denominator in lowest terms is nine. This number occurs as a
rank over $\mathcal E(G)$ but cannot occur over $\mathbb C[G]$.
Thus projection traces alone cannot yield the sharp bound for $\mathbb C[G]$.

Corollary~\ref{cor:denominators} also gives finite row selection.
Each row may have its own exponent, and the joint operator need
not be bounded.

\begin{maincor}[Finite row selection]\label{cor:C}
Let $H$ be any subgroup of a word-hyperbolic group $G$. Let
$B_j\colon\ell^2(H)^k\to\ell^2(H)$, $j\in J'$, be bounded equivariant,
exponentially square-summable rows. Set
\[
 N=\bigcap_{j\in J'}\ker B_j,\qquad r=k-\dim_{\mathcal N(H)}N .
\]
There is a subfamily of at most $N_G r$ rows with common kernel $N$,
where $N_G$ is as in Corollary~\ref{cor:denominators}. In particular,
$r$ is the trace of a finite matrix projection over $C_r^*(H)$ and
belongs to $N_G^{-1}\mathbb Z\cap\mathbb Z[1/d_H]$.

If $H$ is torsion-free, then $r$ is an integer and the least number
of rows with common kernel $N$ is $r$. For any such choice of $r$
rows the corresponding operator has dense range in $\ell^2(H)^r$.
If $r>0$, one can also select $r$ of the $k$ columns so that the
resulting $r\times r$ matrix acts injectively with dense range.
\end{maincor}

For torsion-free $H$, every nonzero element of $\mathcal E(H)$ acts
injectively on $\ell^2(H)$, so $\mathcal E(H)$ has no zero divisors.
Integrality can fail even under all stretched exponential bounds of
order less than one. Remark~\ref{rem:sharp} gives a single smooth multiplier on the circle of
von Neumann rank $1/2$ whose Fourier coefficients satisfy the corresponding
estimates with $|h|$ replaced by $|h|^\alpha$ for every $0<\alpha<1$
and every $t>0$.

\subsection{Zero divisors and the characteristic of the field}
Kaplansky asked whether the group algebra of a torsion-free group over
a field can have zero divisors \cite[p.~2, Problem~6]{Kap57}.
For the original Rips--Segev groups \cite{RS87}, Theorem~\ref{thm:A}
answers the question of Arzhantseva and Steenbock
\cite[Open Problem~6.1]{AS23} over every field of characteristic zero.
Indeed, these groups are torsion-free and, by Steenbock
\cite[Theorem~3.2]{Ste15}, hyperbolic. Their significance here is that
they lack the unique product property. For a group with this property,
any two finite nonempty supports $A,B$ give an element of $AB$ with a
unique representation as $ab$, where $a\in A$ and $b\in B$. Its
coefficient in the product cannot vanish. Theorem~\ref{thm:A} also
applies to the torsion-free hyperbolic groups without unique products
and with Kazhdan's property~$(T)$ constructed in
\cite[Corollary~2.2]{AS23}.

For torsion-free virtually compact special groups, Fisher and
S\'anchez-Peralta \cite[Theorem~1.3(1)]{FSP26} proved that the group
algebra over any division ring embeds in a division ring.
For torsion-free hyperbolic groups in general the characteristic
matters. OpenAI \cite{OAI26a} constructed zero divisors over
$\mathbb F_2$, and Ivanov \cite[Theorem~1.1 and Corollary~1.2]{Iva26}
extended the construction to every odd characteristic.%
\footnote{Direct finiteness holds for all groups in characteristic
zero \cite[p.~122, item~2]{Kap72}. It can fail in characteristic
two \cite{OAI26b} and in every odd characteristic \cite[Theorem~1]{BLMM26a}.
In both cases the groups can be chosen torsion-free and hyperbolic
\cite[Theorem~C(2)]{LM26}.}

For every prime $p$ there is a torsion-free hyperbolic group $G_p$
such that $\mathbb F_p[G_p]$ has zero divisors
\cite[Corollary~5.3 and Proposition~6.9]{MD26},
\cite[Theorem~C(1)]{LM26}. For $p=2$ see also
\cite[Corollary~10.2]{BLMM26b}. The same zero divisors persist
over every field of characteristic $p$. By Theorem~\ref{thm:A},
$K[G_p]$ has no zero divisors for any field $K$ of characteristic
zero. These groups lie outside the virtually compact special class
by the theorem of Fisher and S\'anchez-Peralta, as observed in
\cite[Corollary~11.2]{BLMM26b}. Theorem~\ref{thm:A} also gives a
restriction on support sizes that is uniform over all such subgroups
and fields.

\begin{maincor}\label{cor:D}
For every integer $s\ge1$ there exists $p_0(s)$ with the following
property. Let $H$ be a torsion-free subgroup of any word-hyperbolic
group and let $K$ be a field of characteristic $p>p_0(s)$. If
$a,b\in K[H]\setminus\{0\}$ and $ab=0$, then
\[
 \max\{|\supp a|,|\supp b|\}>s.
\]
\end{maincor}

\begin{proof}
Suppose the assertion fails for some $s$. For infinitely many primes
$p$ we can then choose $H_p$ and $K_p$ as in the statement so that
$K_p[H_p]$ contains two nonzero elements, each supported on at most
$s$ points, whose product is zero. By Mghirbi and Douglas
\cite[Proposition~8.3]{MD26}, $\mathbb C[H_p]$ has zero divisors for
infinitely many of these primes, contradicting Theorem~\ref{thm:A}.
\end{proof}

\section{Equivariant operators and their coefficients}\label{sec:equivariant}

Throughout Sections~\ref{sec:equivariant}--\ref{sec6} we work with the ambient group
  $G$. For an index set
$I$ put $\mathcal H_I=\ell^2(I\times G)$ and write $\mathcal H_k$ if
$I=\{1,\ldots,k\}$. We identify a vector $v\in\mathcal H_I$ with the function
$x\mapsto v(x)\in\ell^2(I)$. Inner products are linear in the second variable.
The left and right translations are given by
\[
  \lambda(g)\delta_{i,y}=\delta_{i,gy},\qquad
  \rho_g\delta_{i,y}=\delta_{i,yg^{-1}}.
\]
On $\ell^2(G)$ the commutant of the right translations is $\mathcal N(G)$,
and the norm closure of the linear span of the left translations is $C_r^*(G)$.

Let $A\colon\mathcal H_I\to\mathcal H_J$ be a bounded equivariant operator.
Its block at positions $(x,y)$ depends only on $xy^{-1}$. Write this block
as $A_{xy^{-1}}$, where $A_g\colon\ell^2(I)\to\ell^2(J)$. Thus, on finitely
supported vectors,
\[
  (Av)(x)=\sum_y A_{xy^{-1}}v(y).
\]
The operator $R_A\colon\mathcal H_I\to\ell^2(J)$ given by $R_Av=(Av)(1)$
determines $A$, since $(Av)(x)=R_A\rho_x v$. For $t\ge0$ define
\[
  |A|_t^2=\sum_{g\in G}e^{2t|g|}\|A_g\|_{\mathrm{HS}}^2
         =\sum_{i\in I,\,y\in G}e^{2t|y|}\|R_A\delta_{i,y}\|^2,
\]
allowing infinity. The last equality follows from $|y^{-1}|=|y|$.
Here $\|A_g\|_{\mathrm{HS}}$ is the Hilbert--Schmidt norm of a single block.
For an operator $S$ between the full Hilbert spaces, $\|S\|_{\mathrm{HS}}^2$
sums the squared absolute values of its entries over all positions and labels.

For a positive equivariant operator $X$ on $\mathcal H_I$ let
\[
  \tau_I(X)=\sum_{i\in I}\langle\delta_{i,1},X\delta_{i,1}\rangle.
\]
For finite $I$ this formula defines a bounded linear functional on all
equivariant endomorphisms. The trace is faithful, since if $\tau_I(X)=0$
for $X\ge0$, then $X^{1/2}$ kills all the identity vectors and hence all
their translates. If $P$ is an equivariant orthogonal projection, Parseval's
identity gives $|P|_0^2=\tau_I(P)$.

\begin{lemma}\label{lem:rectangular-trace}
Suppose that $U\colon\mathcal H_k\to\mathcal H_J$ and
$V\colon\mathcal H_J\to\mathcal H_k$ are bounded equivariant operators and
$k<\infty$. Then
\[
  \tau_k(VU)=\sum_{j\in J}\langle\delta_{j,1},UV\delta_{j,1}\rangle,
\]
where the sum is absolutely convergent. In particular, for a bounded
equivariant $T\colon\mathcal H_k\to\mathcal H_J$,
\[
  \tau_J(\Pi_{\overline{\operatorname{ran}T}})=k-\tau_k(\Pi_{\ker T}).
\]
\end{lemma}

\begin{proof}
Expand the $i$th diagonal entry of $VU$ at $1$ over the basis $\delta_{j,g}$.
The sum of the absolute values is at most
$\|V^*\delta_{i,1}\|\|U\delta_{i,1}\|$. Translating both positions by $\rho_g$
changes $1,g$ into $g^{-1},1$. Thus the product of the two entries becomes
\[
  \langle\delta_{i,g^{-1}},V\delta_{j,1}\rangle\,
  \langle\delta_{j,1},U\delta_{i,g^{-1}}\rangle.
\]
Reordering the absolutely convergent sum proves the identity. Apply it to
the partial isometry in the polar decomposition of $T$ and its adjoint.
Uniqueness of the polar decomposition makes this partial isometry
equivariant. Its initial projection is $I-\Pi_{\ker T}$ and its final
projection is $\Pi_{\overline{\operatorname{ran}T}}$.
\end{proof}

In particular, if $C\colon\mathcal H_k\to\ell^2(G)$ is equivariant and $X$
is an equivariant endomorphism of $\mathcal H_k$, then
\[
  \tau_k(XC^*C)=\langle C^*\delta_1,XC^*\delta_1\rangle.
\]
This identity will allow us to test an operator inequality on one row at a time.

\section{Three estimates on a hyperbolic group}\label{sec:geometry}

\subsection{Convolution on a sphere}
Write $S_n=\{g\in G:|g|=n\}$ and $\mathbb B_n=\{g\in G:|g|\le n\}$.
We use the spherical Haagerup inequality for hyperbolic groups
\cite{dH88}. For the negative curvature case see Jolissaint
\cite[\S3.2]{Jol90}. Nica \cite[inequality~$(H_{\circ})$]{Nic17}
states the spherical estimate for non-elementary hyperbolic groups.
We give the proof for both convolution conventions used below.

\begin{lemma}\label{lem:sphere}
For some $C$ depending only on the Cayley graph, every scalar function $b$
supported on $S_n$ and every $v\in\ell^2(G)$ satisfy
\begin{equation}\label{eq2}
  \max\{\|b*v\|_2,\|v*b\|_2\}\le C(1+n)\|b\|_2\|v\|_2,
  \qquad (b*v)(x)=\sum_z b(xz^{-1})v(z).
\end{equation}
\end{lemma}

\begin{proof}
Use the metric $d_L(u,w)=|u^{-1}w|$. Write $(u|w)_o$ for the Gromov product
\[
  (u|w)_o=\tfrac12\bigl(d_L(o,u)+d_L(o,w)-d_L(u,w)\bigr).
\]
Fix $\delta\ge0$ such that
$(u|w)_o\ge\min\{(u|z)_o,(z|w)_o\}-\delta$ for all four points. Choose a
geodesic spelling of each element once and for all.

First suppose that $v$ is supported on $S_m$ and restrict $b*v$ to $S_l$.
For a term $uv'=w$ with $|u|=n$, $|v'|=m$, $|w|=l$, put
\[
  p=\lfloor(n+l-m)/2\rfloor,\qquad q=n-p.
\]
The triangle inequalities give $0\le p\le\min(n,l)$ and $0\le q\le m$.
Split the chosen words as $u=xt$, $w=yb'$ at distance $p$ from $1$.
On the translate by $u$ of the chosen path for $v'$ let $z$ be the point
at distance $q$ from $u$. Applying the product inequality twice to
$x,u,w,y$ at $1$ gives $(x|y)_1\ge p-2\delta$. At $u$ apply it to $x,1,w,z$
and use $(1|w)_u\ge q-1$. This gives $(x|z)_u\ge q-1-2\delta$. Hence
$y=xh$, $z=xh'$ with $h,h'\in\mathbb B_{4\delta+2}$. The prescribed splits
have the form
\[
  u=xt,\qquad v'=(t^{-1}h')((h')^{-1}hb'),\qquad w=xhb'.
\]

Fix $h,h'$. Make a matrix $F(x,t)$ by placing $|b(u)|$ at the chosen
$p$-split of each $u$ of length $n$, with zero elsewhere. Make a second
matrix $D(t,b')$ by placing $|v(v')|$ at the indicated $q$-split of $v'$.
Indeed, a split $v'=\alpha\beta$ determines $t=h'\alpha^{-1}$ and
$b'=h^{-1}h'\beta$. Thus $\|F\|_{\mathrm{HS}}=\|b\|_2$ and
$\|D\|_{\mathrm{HS}}=\|v\|_2$. The chosen split of $w$ determines $x,b'$
and distinct $w$ give distinct pairs. The absolute contribution for this $w$
is at most $(FD)(x,b')$. Its $\ell^2$-norm over $S_l$ is at most
$\|FD\|_{\mathrm{HS}}\le\|b\|_2\|v\|_2$.

Summing over $h,h'$ gives a uniform bound for these three lengths. For fixed
$l-m$ different input spheres give orthogonal outputs. Sum the resulting
operator norms over the at most $2n+1$ differences $l-m$ and use density.
Inversion of the group elements interchanges the two convolution orders
and preserves the length.
\end{proof}

For a block convolution $A$, taking label norms pointwise gives the scalar
majorant with coefficients $\|A_g\|_{\mathrm{HS}}$. Applying \eqref{eq2} on
each sphere and then Cauchy--Schwarz, we obtain for $t>0$
\begin{equation}\label{eq3}
  \|A\|_{\mathrm{op}}\le C\sum_{m\ge0}(1+m)
  \left(\sum_{g\in S_m}\|A_g\|_{\mathrm{HS}}^2\right)^{1/2}
  \le C_t|A|_t,
\end{equation}
where $C_t=C(\sum_{m\ge0}(1+m)^2 e^{-2tm})^{1/2}$. This also constructs
a bounded operator from any family of blocks of finite $|\cdot|_t$-norm,
by summing the shells in operator norm. Restricting the series in $C_t$
to $m>R$ gives a bound tending to zero uniformly for $|A|_t\le1$.

\subsection{Separating the ends of a geodesic}
From now on we use $d_R(x,y)=|xy^{-1}|$ and abbreviate the product at
the identity by
\[
  (x|y)=\tfrac12\bigl(|x|+|y|-|xy^{-1}|\bigr).
\]
Inversion is an isometry from $d_R$ to $d_L$. In particular the same
product inequality holds. The equality $(x|y)=0$ means that some geodesic
from $x$ to $y$ passes through $1$.

\begin{lemma}\label{lem:separation}
There are $a>0$, an integer $B_0\ge0$, and finitely many triples
$(E_i,F_i,f_i)$ with $E_i,F_i\subseteq G$ and $f_i\colon G\to[0,1]$ such
that the rectangles $E_i\times F_i$ cover all distinct pairs with $(x|y)=0$.
The function $f_i$ is zero on $E_i$, one on $F_i$, and
\begin{equation}\label{eq4}
  |f_i(z)-f_i(y)|\le16e^{-a(z|y)}.
\end{equation}
For either $(E,f)=(E_i,f_i)$ or $(E,f)=(F_i,1-f_i)$ there is a partition
$G=Z_0\sqcup Z_1$ with $E\subseteq Z_0$, $f|_{Z_0}=0$, and
\begin{equation}\label{eq5}
  \begin{aligned}
    (z|y)&\le B_0 &&\text{if }z\in Z_0,\ f(y)\ne0,\\
    (x|z)&\le B_0 &&\text{if }x\in E,\ z\in Z_1.
  \end{aligned}
\end{equation}
\end{lemma}

\begin{proof}
Choose $a>0$ so that $b=e^{a\delta}\le\sqrt{2}$. Put
$r(x,y)=e^{-a(x|y)}$ for distinct points and $r(x,x)=0$. Then
$r(x,y)\le b\max\{r(x,z),r(z,y)\}$. Let $\sigma(x,y)$ be the infimum
of the sums of the $r$-lengths of the edges in finite chains from $x$ to
$y$. We claim that $r/2\le\sigma\le r$. For a chain of cost $S$ choose
the edge crossing the midpoint of the cumulative cost. The subchains before
and after it have cost at most $S/2$. By induction on the number of edges
the $r$-distance between the endpoints of either subchain is at most $S$.
The chosen edge also costs at most $S$. Applying the maximum inequality
twice gives $r(x,y)\le b^2 S\le2S$. The reverse estimate uses a single edge.

Thus $\sigma$ is a metric. The ball $\mathbb B_n$ is an $e^{-an}$-net
in this metric, by taking the point at distance $n$ on a $d_R$-geodesic
from $1$ to any more distant point. Choose a finite $1/32$-net with
centers $p_i$. Set
\[
  h_i(x)=\sigma(p_i,x),\qquad E_i=\{h_i\le1/32\},\qquad F_i=\{h_i\ge1/4\}.
\]
If $x\ne y$ and $(x|y)=0$, then $\sigma(x,y)\ge1/2$. Any center with
$x\in E_i$ therefore has $y\in F_i$. Let $f_i$ be zero for $h_i\le1/16$,
one for $h_i\ge1/8$, and linear in $h_i$ in between. The Lipschitz
constant is $16$, which proves \eqref{eq4}. For the first orientation
take $Z_0=\{h_i\le3/64\}$, and for the second take $Z_0=\{h_i\ge3/16\}$.
In each case the pairs in \eqref{eq5} are at $\sigma$-distance at least
$1/64$. We may take $B_0=\lceil a^{-1}\log64\rceil$.
\end{proof}

\begin{lemma}\label{lem:multiplicity}
For fixed $g\in G$ and $m\ge0$ the number of pairs $(x,z)$ satisfying
\[
  xz^{-1}=g,\qquad |z|=m,\qquad (x|z)\le B_0
\]
is at most $N_0=|\mathbb B_{2B_0+2\delta}|$. The same bound holds if
$|x|=m$ replaces $|z|=m$.
\end{lemma}

\begin{proof}
Since $(g|z^{-1})=m-(x|z)$, two candidates $z_1^{-1},z_2^{-1}$ have
product at least $m-B_0-\delta$. They are at distance at most $2B_0+2\delta$
from one another. Once $z$ is fixed, $x=gz$. For the second assertion
interchange $x,z$ and invert $g$.
\end{proof}

\section{An operator with a prescribed kernel}\label{sec:variational}

Let $B\colon\mathcal H_k\to\mathcal H_{J'}$ satisfy the hypotheses of Theorem~\ref{thm:B} for $H=G$. Put
\[
  N=\ker B,\qquad Q=I-\Pi_N,\qquad d=\tau_k(Q).
\]
We may assume $d>0$, since $d=0$ implies $B=0$. Choose $0<t\le t_0$ with $2t\le a$,
  where $a$ is given by Lemma~\ref{lem:separation}. Put $c=\max\{1,C_t^2\}$ with $C_t$
  as in \eqref{eq3}. Define the positive operator $D_t$ on $\mathcal H_k$ by
\[
 (D_tu)(y)=e^{t|y|}u(y),\qquad
 \operatorname{Dom}D_t
 =\left\{u\in\mathcal H_k:\sum_{y\in G}e^{2t|y|}\|u(y)\|^2<\infty\right\}.
\]
In general $D_t$ is unbounded. We will keep track of its domain.

\subsection{A compact convex set}
Set $J=\{1,\ldots,k\}\times G$, so that $\ell^2(J)=\mathcal H_k$. Call a bounded
  self-adjoint operator $M$ on $\mathcal H_k$ \emph{admissible} if
\begin{equation}\label{eq6}
 M|_N=0,\qquad c\sum_{i=1}^k\sum_{y\in G} e^{2t|y|}\|M\delta_{i,y}\|^2\le1 .
\end{equation}
We impose no equivariance condition on $M$. Using the whole space $\mathcal H_k$ as the
  output space at a single position, define
\[
  T_M\colon\mathcal H_k\longrightarrow\mathcal H_J,\qquad
  (T_Mw)(x)=M\rho_xw.
\]
Its $g$-block has columns $M\delta_{i,g^{-1}}$. By \eqref{eq3} and \eqref{eq6}, the
  blocks define a bounded equivariant operator with $c|T_M|_t^2\le1$ and
  $\|T_M\|_{\mathrm{op}}\le1$. Its identity row is $M$, giving the formula above for
  every $w$. Since $N$ is invariant under right translations, $T_M$ vanishes on $N$.

\begin{lemma}\label{lem:gram-compact}
The set $\mathcal A=\{T_M^*T_M:M\text{ is admissible}\}$ is nonempty, norm compact and
  convex. Each $A\in\mathcal A$ satisfies $0\le A\le Q$.
\end{lemma}

\begin{proof}
We have $0\in\mathcal A$ and $0\le T_M^*T_M\le Q$ by the preceding observations. Denote
  by $K_R$ the projection onto the inputs supported in the ball of radius $R$. By
  self-adjointness and \eqref{eq6},
\[
 \|M(I-K_R)\|_{\mathrm{HS}}=\|(I-K_R)M\|_{\mathrm{HS}}\le c^{-1/2}e^{-tR}.
\]
Thus $K_RMK_R$ approximates $M$ uniformly in operator norm. These corners form a
  bounded set in a finite-dimensional space for each $R$. The conditions on $M$ are
  norm closed, since the inequality in \eqref{eq6} can be checked on finite subsums.
  This proves norm compactness of the admissible family. For fixed $g$, the $g$-block
  of $T_M$ depends continuously on $M$ in Hilbert--Schmidt norm, as it has just $k$
  columns. The uniform tail estimate following \eqref{eq3} gives continuity of
  $M\mapsto T_M$ in operator norm.

For two admissible operators $M,L$ and $0\le b\le1$, set $K=(bM^*M+(1-b)L^*L)^{1/2}$. The identity
\[
 \|Kw\|^2=b\|Mw\|^2+(1-b)\|Lw\|^2
\]
gives \eqref{eq6} for $K$. Apply it to $\rho_xw$ and sum over $x$ to obtain
  $T_K^*T_K=bT_M^*T_M+(1-b)T_L^*T_L$.
\end{proof}

\subsection{A simultaneous variational inequality}
Put $\mathcal D=\{I-A:A\in\mathcal A\}$. The polynomial $\sum_{j=1}^n X^j/j$ truncates
  the formal expansion of $-\log(I-X)$. Minimizing its trace gives the inverse
  estimates we need even when the logarithm itself is undefined on the prescribed
  kernel.

\begin{proposition}\label{prop:variation}
There exists $X\in\mathcal D$ such that, for every $Y\in\mathcal D$ and every integer $n\ge1$,
\begin{equation}\label{eq7}
 \sum_{j=0}^{n-1}\tau_k\bigl(X^j(I-Y)\bigr)\le d .
\end{equation}
For $A=I-X$ this condition is equivalent to
\[
 \tau_k\bigl((A+\varepsilon I)^{-1}D\bigr)\le d
 \qquad (D\in\mathcal A,\ \varepsilon>0).
\]
The assertion remains valid if we replace $\mathcal A$ by any nonempty norm compact
  convex subset and define $\mathcal D$ accordingly.
\end{proposition}

\begin{proof}
We use only compactness, convexity and the inequalities $0\le A\le Q$ of
  Lemma~\ref{lem:gram-compact}. For fixed $n$ minimize
  $X\mapsto\sum_{j=1}^n\tau_k(X^j)/j$ on $\mathcal D$. Let $X_n$ be a minimizer.
  Differentiate along the line segment from $X_n$ to $Y$. By cyclicity the $j$ terms in
  the derivative of $\tau_k(X^j)$ have equal traces. We obtain
\[
 0\le\sum_{j=0}^{n-1}\tau_k\bigl(X_n^j(Y-X_n)\bigr)
   =\tau_k(I-X_n^n)-\sum_{j=0}^{n-1}\tau_k\bigl(X_n^j(I-Y)\bigr).
\]
Every $X\in\mathcal D$ is a positive contraction fixing $N$ pointwise, so $0\le
  I-X^n\le Q$. Hence $X_n$ satisfies \eqref{eq7} for all $Y$ at this $n$. Moreover,
\[
 \tau_k\bigl(X^j(I-Y)\bigr)
  =\tau_k\bigl((I-Y)^{1/2}X^j(I-Y)^{1/2}\bigr)\ge0 .
\]
The closed subsets of $\mathcal D$ defined by \eqref{eq7} for all $Y$ at a fixed $n$
  therefore decrease with $n$. Compactness gives a common point.

For the equivalence expand $(A+\varepsilon I)^{-1}$ in the norm-convergent series
  $\sum_{j\ge0}(1+\varepsilon)^{-j-1}X^j$. The traced terms after multiplication by
  $D=I-Y$ are nonnegative. Thus \eqref{eq7} implies the resolvent bound. Conversely,
  keep the first $n$ terms in the series and let $\varepsilon$ decrease to zero.
\end{proof}

\subsection{Solving the adjoint equation}
Choose $X$ as in Proposition~\ref{prop:variation}, and choose an admissible $M$ with
  $A=I-X=T^*T$, where $T=T_M$. Put $P=\Pi_{\overline{\operatorname{ran} T}}$.

\begin{proposition}\label{prop:adjoint}
For every $u\in N^\perp\cap\operatorname{Dom}D_t$ there is a unique
  $v\in\overline{\operatorname{ran} T}$ with $T^*v=u$. It satisfies $\|v\|^2\le
  dc\|D_tu\|^2$.
\end{proposition}

\begin{proof}
We may suppose that $u\ne0$. Define $C_u\colon\mathcal H_k\to\ell^2(G)$ by
\[
 (C_uw)(x)=\frac{\langle u,\rho_xw\rangle}{\sqrt c\,\|D_tu\|}.
\]
Its row $L=R_{C_u}$ annihilates $N$, and the weighted squared column sum of $L$ is
  $1/c$. Thus $C_u$ is bounded by \eqref{eq3}. Put $M_u=(L^*L)^{1/2}$. Since
  $\|M_uw\|=\|Lw\|$ for every $w$, $M_u$ is admissible and summing over translates
  gives $T_{M_u}^*T_{M_u}=C_u^*C_u$. Hence $I-C_u^*C_u$ is an allowed test in
  \eqref{eq7}.

By Lemma~\ref{lem:rectangular-trace} and $C_u^*\delta_1=u/(\sqrt c\,\|D_tu\|)$, we obtain
\begin{equation}\label{eq8}
 \sum_{j=0}^{n-1}\langle u,X^ju\rangle\le dc\|D_tu\|^2\qquad(n\ge1).
\end{equation}
Equivalently, $\langle u,(A+\varepsilon I)^{-1}u\rangle\le dc\|D_tu\|^2$ for every
  $\varepsilon>0$. Applying Cauchy--Schwarz to $(A+\varepsilon I)^{-1/2}u$ and
  $(A+\varepsilon I)^{1/2}w$ gives
\[
 |\langle u,w\rangle|^2\le dc\|D_tu\|^2\bigl(\|Tw\|^2+\varepsilon\|w\|^2\bigr).
\]
Letting $\varepsilon$ tend to zero, we see that $Tw\mapsto\langle u,w\rangle$ is a
  well-defined bounded linear functional on $\operatorname{ran} T$. Its extension to
  $\overline{\operatorname{ran} T}$ is represented by a vector $v$ of norm at most
  $\sqrt{dc}\,\|D_tu\|$. Thus $\langle v,Tw\rangle=\langle u,w\rangle$ for every $w$,
  which proves $T^*v=u$. Uniqueness follows from $\ker T^*=(\operatorname{ran}
  T)^\perp$.
\end{proof}

\begin{corollary}\label{cor:weighted-lift}
One has $\ker T=N$ and $|P|_0^2=\tau_J(P)=d$. Moreover,
\begin{equation}\label{eq9}
 \|P\xi\|^2\le dc\|D_tT^*\xi\|^2
 \qquad(\xi\in\mathcal H_J,\ T^*\xi\in\operatorname{Dom}D_t).
\end{equation}
\end{corollary}

\begin{proof}
For every output label $j$ and every $g\in G$,
\[
 B^*\delta_{j,g}=\rho_{g^{-1}}B^*\delta_{j,1},\qquad
 \|D_tB^*\delta_{j,g}\|\le e^{t|g|}\|D_tB^*\delta_{j,1}\|<\infty.
\]
These vectors belong to $N^\perp$, and their closed linear span is $N^\perp$. By
  Proposition~\ref{prop:adjoint} they lie in $\operatorname{ran} T^*$. Since $T$ kills
  $N$, we get $\ker T=N$. Lemma~\ref{lem:rectangular-trace} proves the trace equality.
  Finally $P\xi$ is the unique solution in $\overline{\operatorname{ran} T}$ of
  $T^*v=T^*\xi$. Apply Proposition~\ref{prop:adjoint}.
\end{proof}

\begin{remark}\label{rem:no-gap}
No spectral gap for $B$ is assumed. For instance, if $g$ has infinite order, then
  $B=1-\lambda(g)$ is injective because its kernel consists of square-summable
  functions constant on infinite orbits. Yet the unit vectors
  $m^{-1/2}\sum_{i=1}^m\delta_{g^i}$ have images of norm $\sqrt{2/m}$. In this example
  $k=d=1$ and the selected $T$ satisfies $T^*T=c^{-1}I$. Indeed, take $u=\delta_1$ in
  Proposition~\ref{prop:adjoint}. We get $T^*v=\delta_1$ with $\|v\|\le\sqrt c$,
  whereas $\|T\delta_1\|\le1/\sqrt c$ by \eqref{eq6}. Equality in Cauchy--Schwarz
  forces $v=cT\delta_1$. Equivariance gives the assertion.
\end{remark}

\subsection{Uniqueness of the Gram operator}
Once $N$ and the constants in \eqref{eq6} are fixed, the variational condition
  determines $T_M^*T_M$ uniquely. Different choices of $M$ can nevertheless give
  different range projections, as we shall see in Example~\ref{ex:cyclic}.

\begin{proposition}\label{prop:gram-unique}
There is only one $A\in\mathcal A$ for which $X=I-A$ satisfies \eqref{eq7}. More
  generally, let $A$ be this operator. If $D\in\mathcal A$ satisfies
\[
 \limsup_{\varepsilon\downarrow0}
 \tau_k\bigl((D+\varepsilon I)^{-1}(A-D)\bigr)\le0 ,
\]
then $A=D$.
\end{proposition}

\begin{proof}
Write $S=A+\varepsilon I$, $F=D+\varepsilon I$ and $\|Z\|_{2,\tau}^2=\tau_k(Z^*Z)$.
  Since $S,F\le(1+\varepsilon)I$, the resolvent identity and cyclicity give
\begin{align*}
 \frac{\|D-A\|_{2,\tau}^2}{(1+\varepsilon)^2}
 &\le \|S^{-1/2}(D-A)F^{-1/2}\|_{2,\tau}^2\\
 &=\tau_k\bigl((S^{-1}-F^{-1})(D-A)\bigr)\\
 &\le d-\tau_k(S^{-1}A)+\tau_k\bigl(F^{-1}(A-D)\bigr).
\end{align*}
The last line uses Proposition~\ref{prop:variation} with test $D$. By
  Corollary~\ref{cor:weighted-lift}, the kernel of $A$ is $N$, so $S^{-1}A$ increases
  strongly to $Q$ as $\varepsilon$ decreases to zero. In particular its trace tends to
  $d$. Taking upper limits proves $A=D$ by faithfulness. If $I-D$ also satisfies
  \eqref{eq7}, then $\tau_k(F^{-1}A)\le d$ and $\tau_k(F^{-1}D)\to d$ by the same
  argument. This proves uniqueness.
\end{proof}

\section{Localization of the range projection}\label{sec5}

Fix $T$ as in Section~\ref{sec:variational} and put $P=\Pi_{\overline{\operatorname{ran}T}}$.
In this section we use only $PT=T$, $|P|_0^2=d$, $c|T|_t^2\le 1$
and \eqref{eq9}, in addition to equivariance and the fact that $P$ is an
orthogonal projection. Choose either orientation $(E,f)$ in Lemma~\ref{lem:separation}.
We use the same notation for a function of the group position and its
multiplication operator on any of the spaces $\mathcal H_I$.

For $p\ge 0$ and $0\le L<\infty$ put
\[
 v(m)=(1+\min\{m,L\})^p,\qquad
 (V\eta)(x)=v(|x|)\eta(x),\qquad
 Z^2=\sum_{g\in G} v(|g|)^2\|P_g\|_{\mathrm{HS}}^2 .
\]
The function $v$ is nondecreasing and $v(m+n)\le v(m)v(n)$.
For now the only bound on $Z$ is $Z^2\le (1+L)^{2p}d$.

\begin{proposition}\label{prop51}
There exist constants $A_p,B_p$ independent of $L$ and of the orientation
such that
\begin{equation}\label{eq10}
  \|V\chi_E P f P\|_{\mathrm{HS}}\le\sqrt d\,(A_p+B_p Z).
\end{equation}
\end{proposition}

The norm on the left is taken over all input and output positions and all
labels. Even when $P$ is nonzero and $G$ is infinite, so that $P$ itself
is not Hilbert--Schmidt, the separation between $E$ and the support of $f$
makes this estimate possible.

\begin{proof}
We want to apply \eqref{eq9} to $\xi=fP\delta_{j,x}$ with $x\in E$.
We first have to prove that $T^*fP\delta_{j,x}\in\operatorname{Dom}D_t$.
To this end we truncate the exponential weight independently of $L$.
For $0\le R<\infty$ put
\[
 D_{t,R}=D_t\chi_{\{|y|\le R\}},\qquad U_R=(fT-Tf)D_{t,R}.
\]
All operators in the following identity are bounded. Using $PT=T$ and
$\chi_E f=0$, we have
\begin{equation}\label{eq11}
 W_R:= V\chi_E P f T D_{t,R}=V\chi_E(PU_R-U_R).
\end{equation}
The block of $U_R$ at positions $z,y$ is
\[
 U_R(z,y)=\mathbf 1_{\{|y|\le R\}}\bigl(f(z)-f(y)\bigr)e^{t|y|}T_{zy^{-1}}.
\]
Write $Q_m^i=\chi_{S_m\cap Z_i}$ for $i=0,1$, using the partition in
Lemma~\ref{lem:separation}. In the sum for $PU_R$ we split the intermediate position $z$
according to these projections. On each part we estimate one factor in
Hilbert--Schmidt norm and the other in operator norm.

\smallskip
\noindent\emph{The part $z\in S_m\cap Z_0$.}
Here $f(z)=0$. If a block is nonzero, $f(y)\ne 0$, so \eqref{eq5} gives
\[
 |y|=|zy^{-1}|-m+2(z|y)\le |zy^{-1}|-m+2B_0.
\]
For fixed $g=zy^{-1}$ the number of such pairs is at most $N_0$ by the
second assertion of Lemma~\ref{lem:multiplicity}. Summing squared block norms therefore gives
\begin{equation}\label{eq12}
 \|Q_m^0 U_R\|_{\mathrm{HS}}\le \alpha e^{-tm}|T|_t,\qquad
 \alpha=\sqrt{N_0}\,e^{2tB_0}.
\end{equation}
This estimate also controls the direct term in \eqref{eq11}, since
$E\subseteq Z_0$.

For $w$ supported on $S_m\cap Z_0$, let $u(z)=\|w(z)\|$ and
$a_1(g)=v(|g|)\|P_g\|_{\mathrm{HS}}$. Since
$v(|x|)\le v(|xz^{-1}|)v(m)$ for $|z|=m$,
\[
 \|(VPw)(x)\|\le v(m)(a_1*u)(x).
\]
Here $\|a_1\|_2=Z$ and $u$ is supported on $S_m$. Right convolution by
$u$ in \eqref{eq2} gives
\begin{equation}\label{eq13}
 \|VPQ_m^0\|_{\mathrm{op}}\le C(1+m)v(m)Z .
\end{equation}

\noindent\emph{The part $z\in S_m\cap Z_1$.}
If $x\in E$, then \eqref{eq5} gives $|x|\le |xz^{-1}|-m+2B_0$.
Thus $v(|x|)\le (1+2B_0)^p v(|xz^{-1}|)$.
The first assertion of Lemma~\ref{lem:multiplicity}, now with $xz^{-1}$ fixed, yields
\begin{equation}\label{eq14}
 \|V\chi_E P Q_m^1\|_{\mathrm{HS}}\le\beta_p Z,\qquad
 \beta_p=\sqrt{N_0}(1+2B_0)^p.
\end{equation}
It remains to bound $Q_m^1 U_R$. By \eqref{eq4}, $|z|=m$ and $2t\le a$ imply
\[
 |f(z)-f(y)|e^{t|y|}
 \le 16e^{-tm}e^{t|zy^{-1}|}e^{-(a-2t)(z|y)}
 \le 16e^{-tm}e^{t|zy^{-1}|}.
\]
Put $b(g)=e^{t|g|}\|T_g\|_{\mathrm{HS}}$ and $b^\vee(g)=b(g^{-1})$.
We know only that $b\in\ell^2(G)$, which by itself does not imply
boundedness of convolution by $b$. Instead take any input $w$ and an
output test vector $\eta$ supported on $S_m\cap Z_1$. Put
$q(y)=\|w(y)\|$ and $u(z)=\|\eta(z)\|$. Then
\begin{align*}
 |\langle\eta,U_R w\rangle|
 &\le 16e^{-tm}\sum_y q(y)\sum_z b(zy^{-1})u(z)\\
 &=16e^{-tm}\langle q,b^\vee*u\rangle\\
 &\le 16C(1+m)e^{-tm}|T|_t\|\eta\|\|w\|.
\end{align*}
In the last line we used \eqref{eq2} with the sphere-supported vector on
the right. It follows that
\begin{equation}\label{eq15}
 \|Q_m^1 U_R\|_{\mathrm{op}}\le 16C(1+m)e^{-tm}|T|_t.
\end{equation}

\noindent\emph{Summation and removal of the input truncation.}
For $q\ge 0$ set $H_q=\sum_{m\ge 0}(1+m)^q e^{-tm}$ and take
\[
 A_p=\alpha H_p,\qquad B_p=C(\alpha H_{p+1}+16\beta_p H_1).
\]
Since $v(m)\le(1+m)^p$, \eqref{eq12} bounds $\|V\chi_E U_R\|_{\mathrm{HS}}$
by $A_p|T|_t$. For $V\chi_E P U_R$ use
\[
 V\chi_E P U_R
 =\sum_{m\ge 0}\sum_{i=0}^1(V\chi_E P Q_m^i)(Q_m^i U_R).
\]
For $i=0$ multiply the bounds \eqref{eq12} and \eqref{eq13}, and for $i=1$
multiply \eqref{eq14} and \eqref{eq15}. By the ideal property of
Hilbert--Schmidt operators the series converges absolutely in
Hilbert--Schmidt norm, with sum of norms at most $B_p Z|T|_t$. It
represents the indicated product because the intermediate projections
sum strongly to $I$. Hence
\begin{equation}\label{eq16}
 \|W_R\|_{\mathrm{HS}}\le |T|_t(A_p+B_p Z).
\end{equation}

Expanding the squared norm in \eqref{eq16} by rows gives
\[
 \|W_R\|_{\mathrm{HS}}^2
 =\sum_{x\in E}\sum_{j\in J}v(|x|)^2
   \sum_{i=1}^k\sum_{|y|\le R} e^{2t|y|}
   \bigl|(T^*fP\delta_{j,x})(i,y)\bigr|^2 .
\]
The sum increases with $R$ and the bound in \eqref{eq16} is independent
of $R$. Consequently $T^*fP\delta_{j,x}\in\operatorname{Dom}D_t$ for every
$x\in E$ and $j\in J$. Since $f$ is real, the squared norm of the
corresponding row of $V\chi_E P f P$ is $v(|x|)^2\|P f P\delta_{j,x}\|^2$.
We can now apply \eqref{eq9} to $fP\delta_{j,x}$ and sum to obtain
\[
 \|V\chi_E P f P\|_{\mathrm{HS}}^2
 \le dc\lim_{R\to\infty}\|W_R\|_{\mathrm{HS}}^2
 \le dc|T|_t^2(A_p+B_p Z)^2
 \le d(A_p+B_p Z)^2.
\]
This proves \eqref{eq10}.
\end{proof}

\section{Polynomial decay of the range projection}\label{sec6}

Let $s$ be the number of triples in Lemma~\ref{lem:separation}. We retain the notation
$v,V,Z$ of Section~\ref{sec5}. For $p\ge 0$ put
\[
 M_p=\sum_{g\in G}(1+|g|)^{2p}\|P_g\|_{\mathrm{HS}}^2 .
\]
We know from Corollary~\ref{cor:weighted-lift} that $M_0=d$.

\begin{lemma}\label{lem61}
For every $p\ge 0$ and every finite $L\ge 0$ one has
\begin{equation}\label{eq17}
 \sum_{\substack{x\ne y\\ (x|y)=0}}
 \min\{v(|x|),v(|y|)\}^2\|P_{xy^{-1}}\|_{\mathrm{HS}}^2
 \le 4sd(A_p+B_p Z)^2.
\end{equation}
\end{lemma}

\begin{proof}
On $E_i\times F_i$, use $P^2=P$ to write
\[
 \chi_{E_i}P\chi_{F_i}
 =\chi_{E_i}P f_i P\chi_{F_i}+\chi_{E_i}P(1-f_i)P\chi_{F_i}.
\]
For the first summand Proposition~\ref{prop51} bounds the
Hilbert--Schmidt norm after multiplication by $V$ on the left.
For the second, take its adjoint and use the same proposition for
$(F_i,1-f_i)$. This bounds the norm with $V$ on the right of the original
summand. Weighting each block by the smaller endpoint weight can only
decrease both sums of squares. The inequality
$\|u+w\|^2\le 2\|u\|^2+2\|w\|^2$ and the finite covering of the required
pairs prove \eqref{eq17}.
\end{proof}

\begin{proposition}\label{prop62}
For every $p\ge 0$ one has $M_p<\infty$.
\end{proposition}

\begin{proof}
Suppose $M_p<\infty$. Since $Z^2\le M_p$, the right side of
\eqref{eq17} is bounded independently of $L$. Letting $L\to\infty$
by monotone convergence gives
\[
 \sum_{\substack{x\ne y\\ (x|y)=0}}
 (1+\min\{|x|,|y|\})^{2p}\|P_{xy^{-1}}\|_{\mathrm{HS}}^2<\infty .
\]
For each $g$ of length $m\ge6$, split a fixed geodesic spelling
$g=uw$ at each integer suffix length $j$ with $m/3\le j\le 2m/3$.
The pair $(x,y)=(u,w^{-1})$ satisfies $xy^{-1}=g$, $(x|y)=0$ and
$\min\{|x|,|y|\}\ge m/3$. It determines both $g$ and $j=|y|$.
Thus each $g$ contributes at least $m/6$ distinct terms, each of
weight at least $3^{-2p}(1+m)^{2p}$. Consequently
\[
 \sum_{|g|\ge6}|g|(1+|g|)^{2p}\|P_g\|_{\mathrm{HS}}^2<\infty .
\]
Adding the finitely many shorter terms and $M_p$ gives
$M_{p+1/2}<\infty$. Starting from $M_0=d$, induction gives all
nonnegative half-integer exponents, and monotonicity gives every
$p\ge0$.
\end{proof}

\begin{theorem}\label{thm63}
For the projection $P$ constructed above one has
\begin{equation}\label{eq18}
 P\in\mathcal K(\ell^2(J))\otimes_{\min} C_r^*(G).
\end{equation}
Here $\mathcal K(\ell^2(J))$ denotes the algebra of compact operators.
Equivalently, $P$ is a norm limit of matrices with finite group support
and only finitely many nonzero rows and columns of labels.
\end{theorem}

\begin{proof}
Put $P^{(m)}=\sum_{g\in S_m}P_g\otimes\lambda(g)$.
Four iterations in the proof of Proposition~\ref{prop62} give $M_2<\infty$.
Applying \eqref{eq3} to single shells and using Cauchy--Schwarz, we obtain
\[
 \sum_{m\ge 0}\|P^{(m)}\|_{\mathrm{op}}
 \le C\sum_{m\ge 0}(1+m)
       \left(\sum_{g\in S_m}\|P_g\|_{\mathrm{HS}}^2\right)^{1/2}
 \le C\left(\sum_{m\ge 0}(1+m)^{-2}\right)^{1/2}\sqrt{M_2}.
\]
Thus the series converges in norm. Its sum agrees with $P$ on every
matrix entry. Each sphere is finite and each $P_g$ is Hilbert--Schmidt,
hence a norm limit of finite coordinate matrices. This proves \eqref{eq18}.
\end{proof}

\begin{remark}\label{rem64}
The counting of middle cuts in Proposition~\ref{prop62} works for every
word metric. The separation and multiplicity estimates in Lemmas~\ref{lem:separation}
and~\ref{lem:multiplicity} can both fail, even for $\mathbb Z^2$ with the standard generators.
For instance, $(n,0)$ and $(-n,0)$ have Gromov product zero. Join them
by the path through $(n,n)$ and $(-n,n)$ along three sides of the
rectangle. Every adjacent pair has Gromov product at least $n-1/2$.
A separating function satisfying \eqref{eq4} would give
$1\le 64ne^{-a(n-1/2)}$, which is impossible for large $n$. Also, for
$0\le j\le n$, the points $x_j=(j,n-j)$ and $z_j=(j-n,-j)$ have difference
$(n,n)$, both have length $n$, and $(x_j\mid z_j)=0$. This contradicts
a uniform bound as in Lemma~\ref{lem:multiplicity}.
\end{remark}

\section{Passage to subgroups and proof of Theorem B}\label{sec:subgroup}

\subsection{Passing to a finite matrix}
We first replace a projection as in \eqref{eq18} by an equivalent
projection in a finite matrix algebra. This step works for any
countable group $K$.
In this subsection the translations and traces are those of $K$.

\begin{lemma}\label{lem:compression}
Let $P$ be an orthogonal projection in
$\mathcal K(\ell^2(J))\otimes_{\min}C_r^*(K)$. There exist $n\ge1$,
an orthogonal projection $R\in M_n(C_r^*(K))$ and an equivariant
partial isometry $V\colon\ell^2(J\times K)\to\ell^2(K)^n$ with
\[
 V^*V=P,\qquad VV^*=R .
\]
In particular, $\tau_n(R)=\tau_J(P)$.
\end{lemma}

\begin{proof}
For $P=0$ take $n=1$, $V=0$ and $R=0$. Otherwise, by finite matrix approximation
choose a finite set of $n$ labels such that the coordinate inclusion
$L\colon\ell^2(K)^n\to\ell^2(J\times K)$ and $E=LL^*$ satisfy
$\|(I-E)P\|_{\mathrm{op}}<1$. Then $A=PEP$ is positive and invertible in
the corner with unit $P$, since $\|P-A\|_{\mathrm{op}}<1$. Taking the
inverse square root in that corner, put
\[
 V=L^*P A^{-1/2},\qquad R=VV^* .
\]
The factors of $V$ intertwine right translations, and
$V^*V=A^{-1/2}AA^{-1/2}=P$. Thus $V$ is an equivariant partial
isometry and $R=L^*P A^{-1}PL$ is a projection in $M_n(C_r^*(K))$.
Lemma~\ref{lem:rectangular-trace} gives $\tau_n(R)=\tau_J(P)$.
\end{proof}

For $H=G$, the polar partial isometry of $T$ has initial projection
$I-\Pi_{\ker B}$ and final projection $P$ by
Corollary~\ref{cor:weighted-lift}. By Theorem~\ref{thm63} we can apply
Lemma~\ref{lem:compression} to $P$. Composing the two partial isometries
gives $W$ in Theorem~\ref{thm:B}. For arbitrary $H$ we need a projection
over $C_r^*(H)$. We first arrange that the selected Gram operator
respects the right cosets of $H$.

\subsection{Variational selection on the right cosets}
Let $B$ be as in Theorem~\ref{thm:B}. For each right coset $C=Ha$,
identify $\ell^2(H)$ with $\ell^2(C)$ by sending $\delta_h$ to
$\delta_{ha}$. Transport $B$ by this identification on each input and
output label. The resulting operator on the coset is independent of the
choice of $a$ by $H$-equivariance. Right translations permute the
cosets and intertwine these copies of $B$. Their direct sum therefore
defines a $G$-equivariant operator
$\widehat B\colon\mathcal H_k\to\mathcal H_{J'}$ of the same norm.
Its rows at $1$ are the original rows extended by zero. Its kernel
projection is the direct sum of the transported kernel projections, so
\[
 \rk_G\widehat B=\rk_H B=d.
\]
If $d=0$, faithfulness gives $\ker B=\ell^2(H)^k$ and we may take
$n=1$, $W=0$ and $R=0$. Suppose $d>0$ and use the notation
of Section~\ref{sec:variational} with $N=\ker\widehat B$.

\begin{lemma}\label{lem:cosets}
There is an admissible $M$ such that both $M$ and $A=T_M^*T_M$ preserve
each $\ell^2(C)^k$, $C\in H\backslash G$, and $X=I-A$ satisfies
\eqref{eq7} for every $Y\in\mathcal D$.
\end{lemma}

\begin{proof}
For a bounded operator $S$ on $\mathcal H_k$ put
\[
 \mathsf E(S)=\sum_{C\in H\backslash G}\chi_C S\chi_C .
\]
Orthogonality gives strong convergence and
$\|\mathsf E(S)\|_{\mathrm{op}}\le\|S\|_{\mathrm{op}}$.
Right translations permute the cosets, so $\mathsf E$ preserves
equivariance.

For $D=T_{M_0}^*T_{M_0}\in\mathcal A$ with $M_0$ admissible, set
$M=\bigl(\mathsf E(M_0^*M_0)\bigr)^{1/2}$. Then $M$ preserves the coset spaces and
\[
 \|Mw\|^2=\sum_C\|M_0\chi_C w\|^2.
\]
Since $\chi_C N\subseteq N$, the operator $M$ kills $N$. On each basis
vector the column norm is unchanged, so \eqref{eq6} holds. The relation
$\chi_C\rho_x=\rho_x\chi_{Cx}$ lets us permute the cosets separately
for each $x$. Thus
\begin{align*}
 \|T_Mw\|^2
 &=\sum_{x\in G}\sum_C\|M_0\chi_C\rho_x w\|^2
   =\sum_C\sum_{x\in G}\|M_0\rho_x\chi_C w\|^2\\
 &=\sum_C\langle\chi_Cw,D\chi_Cw\rangle
   =\langle w,\mathsf E(D)w\rangle .
\end{align*}
Polarization yields $T_M^*T_M=\mathsf E(D)$. It follows that
the compact convex set $\mathcal A$ is mapped by $\mathsf E$ onto
\[
 \mathcal A_H=\mathsf E(\mathcal A)
      =\{D\in\mathcal A:\mathsf E(D)=D\}.
\]
This is a nonempty norm compact convex subset of $\mathcal A$. Each
of its elements is realized by an admissible $M$ preserving the coset spaces.

Apply Proposition~\ref{prop:variation} to $\mathcal A_H$ and write
$X=I-A$ for the resulting operator, with $A\in\mathcal A_H$. For an
arbitrary $Y\in\mathcal D$, put $D=I-Y$. Since $X$ commutes with $\chi_H$,
\[
 \chi_H X^jD\chi_H=X^j\chi_HD\chi_H
                 =\chi_H X^j\mathsf E(D)\chi_H .
\]
Taking the diagonal entries at the identity and using
$\mathsf E(D)\in\mathcal A_H$ gives
\[
 \sum_{j=0}^{n-1}\tau_k\bigl(X^j(I-Y)\bigr)
   =\sum_{j=0}^{n-1}\tau_k\bigl(X^j\mathsf E(D)\bigr)\le d
 \qquad(n\ge1).
\]
Thus \eqref{eq7} holds even for the tests in
Proposition~\ref{prop:adjoint} arising from vectors supported on several
cosets.
\end{proof}

By Proposition~\ref{prop:gram-unique}, all solutions of \eqref{eq7} give
the same $A$. The proof below uses only the existence statement in
Lemma~\ref{lem:cosets}.

\subsection{Changing the output coordinates}
\begin{proof}[Completion of the proof of Theorem~\ref{thm:B}]
Take $T=T_M$ as in Lemma~\ref{lem:cosets}. By
Corollary~\ref{cor:weighted-lift} and Theorem~\ref{thm63}, the projection
$P$ onto $\overline{\operatorname{ran}T}$ satisfies
\[
 P\in\mathcal K(\ell^2(J))\otimes_{\min}C_r^*(G),\qquad \tau_J(P)=d.
\]
Recall that an output label is a pair $\alpha=(i,a)\in J$. The column
of $T_g$ at input label $l$ is $M\delta_{l,g^{-1}}$. Its $\alpha$-entry
can be nonzero only if $g^{-1}\in Ha$, or equivalently $ag\in H$.
Define a unitary $U$ on $\mathcal H_J$ by letting it act as
$\lambda(a)$ on label $\alpha=(i,a)$. The coefficients of $UT$ are
then supported on $H$. Since $xy^{-1}\in H$ if and only if $Hx=Hy$,
we have $\chi_CUT=UT\chi_C$ for every right coset $C$. Thus $\chi_C$
preserves $\overline{\operatorname{ran}UT}$ and, by self-adjointness,
its orthogonal complement. It follows that $UPU^*$ commutes with every
$\chi_C$.

For $\beta=(i',b)$ and the matrix unit $e_{\alpha\beta}$ one has
\[
 U(e_{\alpha\beta}\otimes\lambda(g))U^*
   =e_{\alpha\beta}\otimes\lambda(agb^{-1}).
\]
Consequently conjugation by $U$ preserves the algebra in \eqref{eq18}.
The lengths $|a|$ need not be bounded as the label varies. This is why
we establish norm approximation before changing the output coordinates.
For each label the diagonal of $P$ is constant in the group position,
so $\tau_J(UPU^*)=\tau_J(P)$.

Let $P_H$ be the restriction of $UPU^*$ to $\ell^2(J\times H)$. This is
a projection, and its trace over $H$ is $d$ since $1\in H$. Compression
to this subspace is contractive and discards the coefficients outside
$H$ from every finite approximating matrix. Hence
\[
 P_H\in\mathcal K(\ell^2(J))\otimes_{\min}C_r^*(H).
\]
Let $S\colon\ell^2(H)^k\to\ell^2(J\times H)$ be the restriction of
$UT$ to the identity coset. Since $\ker T=\ker\widehat B$ and $U$ is
unitary, $\ker S=\ker B$. Moreover $UT$ is the direct sum of its
restrictions to the cosets, so $P_H=\Pi_{\overline{\operatorname{ran}S}}$.
Write $S=Z|S|$ for the polar decomposition. Then
\[
 Z^*Z=I-\Pi_{\ker B},\qquad ZZ^*=P_H.
\]
Let $V$ and $R$ be the partial isometry and projection given by
Lemma~\ref{lem:compression} for $P_H$ over $H$.
The composition $W=VZ$ is $H$-equivariant, hence belongs to
$M_{n,k}(\mathcal N(H))$. We have $W^*W=I-\Pi_{\ker B}$ and $WW^*=R$.
Lemma~\ref{lem:rectangular-trace} gives \eqref{eq1}.
\end{proof}

\begin{example}\label{ex:cyclic}
Even for the subgroup $3\mathbb Z$ of $\mathbb Z$, compressing $P$ before
the change of coordinates can give a trace-one operator that is not a
projection. Write $G=\langle a\rangle$ multiplicatively, with its usual
word length, and fix $H=\langle a^3\rangle$. For $q\ge0$ integral set
\[
 m=3q+1,\qquad h=a^{2m+1}\in H,\qquad
 x_0=a^{-m},\qquad x_1=a^{-m-1}.
\]
Consider the projection and the isometry
\[
 B=\frac12\begin{pmatrix}1&h\\ h^{-1}&1\end{pmatrix}\in M_2(\mathbb C[H]),
 \qquad
 L\colon\ell^2(G)\longrightarrow\mathcal H_2,\qquad
 Lf=2^{-1/2}\bigl(\lambda(h)f,f\bigr).
\]
Then $\widehat B=LL^*=Q$, $d=1$, and the vectors
\[
 u_x=L\delta_x=2^{-1/2}(\delta_{1,hx}+\delta_{2,x}),\qquad x\in G,
\]
form an orthonormal basis of $N^\perp$.

We first verify the variational condition. For every admissible $M_0$
we have $M_0=M_0Q$ and $Q\delta_{1,hx}=Q\delta_{2,x}=u_x/\sqrt2$.
Thus the bound in \eqref{eq6} becomes
\[
 c\sum_{x\in G}w(x)\|M_0u_x\|^2\le1,\qquad
 w(x)=\tfrac12\bigl(e^{2t|hx|}+e^{2t|x|}\bigr).
\]
The sum $|hx|+|x|$ is at least $|h|=2m+1$. By convexity the least
possible weight occurs at lengths $m$ and $m+1$ in either order.
Both $x_0$ and $x_1$ attain it. Put $w_*=w(x_0)=w(x_1)$ and
\[
 V=\operatorname{span}\{u_{x_0},u_{x_1}\},\qquad
 \gamma=(2cw_*)^{-1/2},\qquad M=\gamma\Pi_V.
\]
Then $M$ is admissible with equality in \eqref{eq6}. Each $u_{x_i}$
belongs to $\ell^2(Hx_i)^2$, and $Hx_0$ and $Hx_1$ are distinct.
The sum of the two rank-one projections therefore preserves the coset spaces.

Regard $u_{x_i}$ also as vectors in the label space $\ell^2(J)$.
Since $\langle u_{x_i},\rho_y\xi\rangle=(L^*\xi)(x_i y)$, we have
\[
 T_M\xi=\gamma\sum_{i=0}^1 u_{x_i}\otimes\lambda(x_i^{-1})L^*\xi,
 \qquad A=T_M^*T_M=2\gamma^2Q .
\]
For every $D=T_{M_0}^*T_{M_0}\in\mathcal A$ we have $D=QDQ$ and
\[
 \tau_2(D)=\sum_{i=1}^2\|T_{M_0}\delta_{i,1}\|^2
   =\|M_0\|_{\mathrm{HS}}^2
   =\sum_{x\in G}\|M_0u_x\|^2\le(cw_*)^{-1}=2\gamma^2.
\]
As $(A+\varepsilon I)^{-1}Q=(2\gamma^2+\varepsilon)^{-1}Q$, we obtain
\[
 \tau_2\bigl((A+\varepsilon I)^{-1}D\bigr)
   =\frac{\tau_2(D)}{2\gamma^2+\varepsilon}
   \le\frac{2\gamma^2}{2\gamma^2+\varepsilon}\le1=d.
\]
Thus $I-A$ satisfies \eqref{eq7} by Proposition~\ref{prop:variation}.

Identify $V\otimes\ell^2(G)$ with $\ell^2(G)^2$ using the ordered basis
$u_{x_0},u_{x_1}$ of $V$. Since $L^*$ is onto, the range of $T_M$ is
the image of the isometry
\[
 Wf=2^{-1/2}\bigl(\lambda(x_0^{-1})f,\lambda(x_1^{-1})f\bigr).
\]
As $x_0^{-1}x_1=a^{-1}$, the range projection on this space is
\[
 P=WW^*=\tfrac12\begin{pmatrix}I&\lambda(a^{-1})\\
                          \lambda(a)&I\end{pmatrix}.
\]
It vanishes on $V^\perp\otimes\ell^2(G)$. Compression to $H$ kills both
off-diagonal entries since $a\notin H$. The result on $V\otimes\ell^2(H)$
is $\tfrac12 I_2$, which has trace one and squares to $\tfrac14 I_2$.

Now apply $U$. On the labels $(1,hx_i)$ and $(2,x_i)$ the factor
$\lambda(x_i^{-1})$ becomes $\lambda(h)$ and $I$, respectively.
In these four coordinates the range of $UT_M$ is the image of the isometry
\[
 f\longmapsto \tfrac12\bigl(\lambda(h)f,f,\lambda(h)f,f\bigr).
\]
It restricts to an isometry from $\ell^2(H)$ to $\ell^2(H)^4$. Its range
projection over $H$ is the restriction of $UPU^*$ and has trace one.

For comparison, $M'=\sqrt2\,\gamma\Pi_{\mathbb C u_{x_0}}$ is admissible
with equality in \eqref{eq6} and $T_{M'}^*T_{M'}=2\gamma^2Q$.
The range projection of $T_{M'}$ is $\Pi_{\mathbb C u_{x_0}}\otimes I$,
which preserves every coset space. Thus the Gram operator alone does
not determine whether direct compression gives a projection.

Finally, the off-diagonal coefficients of $P$ have length one.
In $UPU^*$, eight entries are $\tfrac14 I$ and the other eight are
$\tfrac14\lambda(h^{\pm1})$. Thus the moments of Section~\ref{sec6} satisfy
\[
 M_p(P)=\tfrac12(1+2^{2p}),\qquad
 M_p(UPU^*)=\tfrac12\bigl(1+(2m+2)^{2p}\bigr).
\]
For fixed $p>0$, $M_p(UPU^*)$ tends to infinity with $q$ while $M_p(P)$ is constant.
\end{example}

\section{Integrality, denominators and zero divisors}\label{sec:index}

\subsection{The torsion-free case}

\begin{proof}[Proof of Theorem~\ref{thm:A}]
By Mineyev and Yu \cite[Theorem~20]{MY02}, the Baum--Connes conjecture
holds for hyperbolic groups and all their subgroups. Since $H$ is
torsion-free, the reduced assembly map
\[
 \mu_H\colon K_0(BH)\longrightarrow K_0(C_r^*(H))
\]
is therefore surjective. Here $BH$ is a classifying space for $H$, and
on the left we use the direct limit of the $K$-homology groups of its
finite subcomplexes.

Let $\tau_*\colon K_0(C_r^*(H))\to\mathbb R$ be induced by the canonical
trace. On the class of a projection $R\in M_n(C_r^*(H))$ it takes the
value $\tau_n(R)$. Atiyah's $L^2$-index theorem \cite[Theorem~(3.8)]{Ati76} gives
\[
 \tau_*(\mu_H(x))=\operatorname{index}(x)\in\mathbb Z
 \qquad(x\in K_0(BH)),
\]
where the index is the push-forward to a point. See
\cite[diagram~(2.8) and Consequence~38]{LR05} and the diagram on
p.~2 of the arXiv version of \cite{Sch01}. Thus every finite matrix
projection over $C_r^*(H)$ has integral trace. Theorem~\ref{thm:B} gives
\[
 \dim_{\mathcal N(H)}\ker B=k-\rk_H B=k-\tau_n(R)\in\mathbb Z .
\]
For $0\ne a\in\mathbb C[H]$ the convolution operator $L_a$ is nonzero,
since $L_a\delta_1=a$. Faithfulness gives $0<\rk_H L_a\le1$, so
$\rk_H L_a=1$. Its kernel projection has trace zero and hence vanishes.
In particular $ab=0$ in $\mathbb C[H]$ implies $b=0$.

If two nonzero elements of $K[H]$ have product zero in characteristic
zero, their coefficients generate a finitely generated subfield of $K$
over $\mathbb Q$. It embeds into $\mathbb C$ by sending a transcendence
basis to algebraically independent complex numbers and extending over the
finite algebraic extension. The induced map of group algebras preserves
both supports and the product, a contradiction.
\end{proof}

The \emph{division closure} of $\mathbb C[H]$ in $\mathcal U(H)$ is
the smallest subring containing $\mathbb C[H]$ and closed under
inversion of elements invertible in $\mathcal U(H)$.

\begin{proof}[Proof of Corollary~\ref{cor:division}]
By Linnell's criterion \cite[Lemma~12.3]{Lin98}, it suffices that every
square matrix over $\mathbb C[H]$ have integral von Neumann rank.
This follows from Theorem~\ref{thm:A} by subtracting the kernel dimension
from the number of columns. For the equivalence see
\cite[Theorem~1.7]{KLS17}.
\end{proof}

\subsection{Uniform denominators and extended division closure}
\begin{proof}[Proof of Corollary~\ref{cor:denominators}]
For a discrete group $L$ write
\[
 \mathcal T(L)=\tau_{L,*}\bigl(K_0(C_r^*(L))\bigr)\subseteq\mathbb R
\]
for the image of the canonical trace on $K_0$. By
Theorem~\ref{thm:B}, $\rk_H B$ belongs to $\mathcal T(H)$. Since
$\tau_{H,*}([1])=1$, so does $k-\rk_H B$.

For $L=H$ and $L=G$, Mineyev and Yu \cite[Theorem~20]{MY02} give
surjectivity of the Baum--Connes assembly map. By L\"uck's modified
trace theorem \cite[Theorem~0.3]{Luc02},
\[
 \mathcal T(L)\subseteq
 \mathbb Z\bigl[\,|F|^{-1}: F\le L,\ |F|<\infty\,\bigr]
 =\mathbb Z[1/d_L].
\]
This restricts the primes in the denominators. To bound their powers
uniformly, we use the ambient group.

By Meintrup and Schick \cite[Theorem~1]{MS02}, the classifying space
for proper $G$-actions admits a finite $G$-CW model $X$. Its equivariant
$K$-homology groups are finitely generated. Indeed, for a cell orbit
with finite stabilizer $F$, suspension and induction give
\[
 K_j^G(G/F\times D^q,G/F\times\partial D^q)
 \cong K_{j-q}^F(\mathrm{pt})
 \cong
 \begin{cases}
 R_{\mathbb C}(F),& j-q\ \text{even},\\
 0,& j-q\ \text{odd}.
 \end{cases}
\]
Here $R_{\mathbb C}(F)$ is the complex representation ring of $F$,
free of finite rank as an abelian group. The claim follows by induction
over the cells using the exact sequence of a pair.

Assembly maps $K_0^G(X)$ onto $K_0(C_r^*(G))$. Thus $\mathcal T(G)$
is a finitely generated subgroup of $\mathbb Q$. Choose a common
denominator $N_G$ for a finite set of generators. The decomposition of
$\ell^2(G)$ over the right cosets of $H$ identifies the restriction of
the left regular representation to $H$ with a direct sum of copies of
the left regular representation of $H$. Hence $C_r^*(H)$ embeds in
$C_r^*(G)$, and evaluation at the identity shows that the inclusion
preserves the canonical trace. It follows that
\[
 \mathcal T(H)\subseteq\mathcal T(G)\subseteq N_G^{-1}\mathbb Z .
\]
Together with the bound for $L=H$ this proves the assertion.
\end{proof}

Following Linnell
and Schick \cite[Definition~1.4 and \S2]{LS12}, we define the
\emph{extended division closure} of $\mathbb C[H]$ in $\mathcal U(H)$
as the smallest subring $S$ containing $\mathbb C[H]$ that is closed
under inversion in $\mathcal U(H)$ and has the following property.
If $x\in S$ and $x\mathcal U(H)=e\mathcal U(H)$ for a central
idempotent $e$ of $\mathcal U(H)$, then $e\in S$.

\begin{proof}[Proof of Corollary~\ref{cor:artinian}]
Fix a word-hyperbolic group $G$ containing $H$. For
$B\in M_n(\mathbb C[H])$, let $p$ be the projection onto
$\overline{\operatorname{ran}B}$. The polar decomposition of $B$ and
the affiliated inverse of $|B|$ on $(\ker B)^\perp$, extended by zero
on $\ker B$, give $B\mathcal U(H)^n=p\mathcal U(H)^n$. Hence
\[
 \dim_{\mathcal N(H)}\bigl(B\mathcal U(H)^n\bigr)=\tau_n(p)=\rk_H B.
\]
By Corollary~\ref{cor:denominators}, multiplying any of these dimensions
by $N_G$ gives an integer, independently of $n$ and $B$. The result follows from
Linnell and Schick \cite[Theorem~2.7]{LS12}.
\end{proof}

\subsection{Finite row selection}
\begin{proof}[Proof of Corollary~\ref{cor:C}]
For each finite $F\subseteq J'$ let $N_F$ be the common kernel of
the rows indexed by $F$, with $N_\varnothing=\ell^2(H)^k$. If $F$
is nonempty, the corresponding operator $B_F$ is bounded and the
minimum of its finitely many exponents is positive. Thus
Corollary~\ref{cor:denominators} gives
$\dim_{\mathcal N(H)}N_F\in N_G^{-1}\mathbb Z$ for every finite $F$,
including the empty set.

If $N_F\ne N$, choose $j$ with $B_j|_{N_F}\ne0$. The initial space of
the polar partial isometry of $B_j\Pi_{N_F}$ is
$N_F\ominus N_{F\cup\{j\}}$, and its final space is
$\overline{B_j(N_F)}$. By faithfulness, discreteness and
Lemma~\ref{lem:rectangular-trace},
\[
 \frac1{N_G}\le
 \dim_{\mathcal N(H)}N_F-\dim_{\mathcal N(H)}N_{F\cup\{j\}}
 =\dim_{\mathcal N(H)}\overline{B_j(N_F)}\le1 .
\]
Start with $F=\varnothing$ and add such a row whenever $N_F\ne N$.
The total drop cannot exceed $r$, so after at most $N_G r$ steps
we have $N_F=N$. If $r=0$, the empty family suffices and the zero
projection realizes $r$. Otherwise, Theorem~\ref{thm:B} and
Corollary~\ref{cor:denominators} applied to $B_F$ give the assertions
about $r$.

Now suppose $H$ is torsion-free. Since $d_H=1$, the finite kernel
dimensions are integers. Each strict drop is therefore exactly one,
so the procedure selects $r$ rows. No smaller family suffices, since
$q$ rows have rank at most $q$. For any choice of $r$ rows defining
$N$, the closure of the image has dimension $r$ in $\ell^2(H)^r$ and
hence is the whole space by faithfulness.

Assume $r>0$ and take such an $F$. The operator $B_F^*$ is injective
and its rows are exponentially square-summable, since the matrix is
finite and inversion preserves length. Applying the row selection just
proved to $B_F^*$ gives $r$ rows defining the zero kernel, with dense image.
Taking the adjoint of this square matrix selects the desired columns of
$B_F$ and preserves injectivity and density of the range.
\end{proof}

\subsection{Exponential coefficients and projection traces}
We verify that $\mathcal E(H)$ is a convolution algebra. By \eqref{eq3},
applied after extending coefficients by zero to $G$, each $a\in\mathcal E(H)$
acts by bounded convolution on $\ell^2(H)$. For $a,b\in\mathcal E(H)$,
take a common exponent $t>0$ and let $0<u<t$. Set
$a_u(h)=e^{u|h|}|a(h)|$ and define $b_u$ similarly. Subadditivity of
length gives
\[
 e^{u|h|}|(a*b)(h)|\le(a_u*b_u)(h).
\]
The right side is in $\ell^2(H)$ since $b_u\in\ell^2(H)$ and $a_u$ acts
by bounded convolution by \eqref{eq3} with exponent $t-u$. Thus
$a*b\in\mathcal E(H)$. When $H$ is torsion-free,
Theorem~\ref{thm:B} and the proof of Theorem~\ref{thm:A} give
$\ker L_a=0$ for every nonzero $a\in\mathcal E(H)$. In particular
$\mathcal E(H)$ has no zero divisors.

\begin{proposition}\label{prop:analytic-ranks}
For any subgroup $H$ of a word-hyperbolic group, the set of von Neumann
ranks of finite matrices over $\mathcal E(H)$ coincides with the set of
traces of projections in matrix algebras over $C_r^*(H)$, allowing all
matrix sizes.
\end{proposition}

\begin{proof}
Theorem~\ref{thm:B} gives one inclusion, since the finitely many
entries of a matrix over $\mathcal E(H)$ admit a common positive
exponent. Conversely, take a projection $P\in M_n(C_r^*(H))$ and
choose a self-adjoint $b\in M_n(\mathbb C[H])$ with $\|b-P\|<1/8$.
Every operator on the segment from $P$ to $b$ has spectrum within
$1/8$ of $\{0,1\}$. Its spectral projection above $1/2$ therefore
varies continuously in norm along the segment. The endpoints $P$ and
$Q=\mathbf 1_{(1/2,\infty)}(b)$ represent the same $K_0$-class, so
$\tau_n(Q)=\tau_n(P)$.

We show that $Q$ has entries in $\mathcal E(H)$. Set $a=2b-I$ and
$D=I-a^2$. Since $2P-I$ is a self-adjoint unitary and
$\|a-(2P-I)\|<1/4$, we have $\|D\|<2/4+1/16=9/16$. The binomial
series gives
\[
 Q=\tfrac12\bigl(I+a(a^2)^{-1/2}\bigr)
   =\tfrac12 I+\tfrac12\sum_{j\ge0}4^{-j}\binom{2j}{j}aD^j .
\]
Choose $R\ge1$ bounding the support radius of $a$ in the restricted
word length. Then $aD^j$ is supported in the ball of radius $(2j+1)R$.
Applying it to the $n$ identity vectors gives
\[
 |aD^j|_0^2
   =\sum_{i=1}^n\|aD^j\delta_{i,1}\|^2
   \le n\|a\|^2\|D\|^{2j}.
\]
Consequently $|aD^j|_t\le\sqrt n\,e^{t(2j+1)R}\|a\|\|D\|^j$.
Choose $t>0$ with $e^{2tR}\|D\|<1$. Since
$4^{-j}\binom{2j}{j}\le1$, the series converges in $|\cdot|_t$.
By \eqref{eq3} its sum agrees with the operator-norm limit $Q$.
Thus $Q\in M_n(\mathcal E(H))$ and $\rk_H Q=\tau_n(P)$.
\end{proof}

\begin{remark}[Sharpness among stretched exponential weights]\label{rem:sharp}
For $H=\mathbb Z$ with its usual length, the conclusion of
Theorem~\ref{thm:B} fails even if one imposes all the conditions
\[
 \sum_{n\in\mathbb Z} e^{2t|n|^\alpha}|\widehat\varphi(n)|^2<\infty
 \qquad(0<\alpha<1,\ t>0)
\]
simultaneously. The torus theorem of Bhowmik, Ray and Sen
\cite[Theorem~2.7(b) in the arXiv version]{BRS19} gives nonzero
functions with this decay supported in arbitrarily short arcs.
Indeed, take $\theta(r)=1/\log^2(2+r)$ for $r\ge0$ and observe that
$\sum_{m\ge1}\theta(m)/m<\infty$. To obtain rank exactly $1/2$, we
adapt Ingham's infinite product construction \cite{Ing34} and verify that
the resulting multiplier is positive throughout the interior of a
semicircle.

Write $\mathbb T=\mathbb R/(2\pi\mathbb Z)$ with normalized Haar
measure. Choose $c_0>0$ so that
\[
 a_j=\frac{c_0}{j\log^2(j+1)}\quad(j\ge1),\qquad
 \sum_{j\ge1}a_j=\pi/2 .
\]
Let $\mu$ be the law on $\mathbb T$ of the sum of independent random
variables uniformly distributed on $[-a_j,a_j]$. The sum converges
absolutely. For $n\ne0$ we have
\[
 |\widehat\mu(n)|=
 \prod_{j\ge1}\left|\frac{\sin(na_j)}{na_j}\right|
 \le C\exp\!\left(-\frac{c_1|n|}{\log^2(2+|n|)}\right)
\]
for constants $C,c_1>0$. Indeed, for $c_2>0$ sufficiently small,
$|n|a_j\ge2$ whenever $j\le c_2|n|/\log^2(2+|n|)$, so each such
factor is at most $1/2$ in absolute value. Hence $\mu$ has a smooth
density $\varphi$. The displayed decay dominates every stretched
exponential of order less than one, giving all the asserted estimates.

The support of $\varphi$ is contained in $[-\pi/2,\pi/2]$. For
$|\theta|<\pi/2$, choose $N\ge2$ so that
$|\theta|+\sum_{j>N}a_j<\sum_{j\le N}a_j$. The density of the first
$N$ summands is continuous and strictly positive in the interior of
its support interval. Averaging its translates over the law of the tail
therefore gives $\varphi(\theta)>0$.

Under the Fourier transform, $\mathcal N(\mathbb Z)=L^\infty(\mathbb T)$
and $C_r^*(\mathbb Z)=C(\mathbb T)$. The projection onto the closure of
the range of multiplication by $\varphi$ is multiplication by the
indicator of a semicircle, so it has trace $1/2$. Every continuous
matrix projection on the circle has constant integral rank, hence
integral trace. Moreover, $\varphi(\theta)\varphi(\theta+\pi)=0$,
which gives two nonzero convolution factors with the same decay bounds.

The scalar example extends to any nontrivial torsion-free subgroup $H$
as above by supporting the coefficients on an infinite cyclic subgroup
$\langle g\rangle$. The inequality $|g^n|\le |n|\,|g|$ preserves the
bounds, and the decomposition over right cosets preserves the rank.
\end{remark}

\section*{Use of artificial intelligence}
The authors used OpenAI Codex to develop the proof of
Theorem~\ref{thm:B}, including the variational construction and the
estimates for the range projection. They also used Codex to construct
examples, check the arguments and prepare the manuscript.

\renewcommand{\bibliofont}{\fontsize{9.4}{11.2}\selectfont}

\end{document}